\documentclass[12pt,a4paper, oneside, bold,secthm,seceqn,amsthm,ussrhead,reqno]{article}
\usepackage[utf8]{inputenc}
\usepackage[english]{babel}
\usepackage[symbol]{footmisc}
\usepackage{amssymb,amsmath,amsthm,amsfonts,xcolor,enumerate,hyperref, comment,longtable, cleveref}
\usepackage{verbatim}
\usepackage{times}
\usepackage{cite}
\usepackage{pdflscape}
\usepackage{ulem}
\usepackage[mathcal]{euscript}
\usepackage{tikz}
\usepackage{hyperref}
 \usepackage{graphicx}
\usepackage{cancel}
\usepackage{stmaryrd}
\usepackage{amsfonts}
\usepackage{amssymb}
\usepackage{times}
\usepackage{xcolor}
\usepackage{tkz-graph}
\usepackage{url}
\usepackage{float}
\usepackage{tasks}
\usepackage{array}

\usepackage{cite}
\usepackage{hyperref}

 \usepackage{fancyhdr} 
\usepackage{amsfonts}
\usepackage{amsmath}
\usepackage{eurosym}
\usepackage{geometry}

\usepackage{caption,booktabs}

\theoremstyle{plain}
\newtheorem{theorem}{Theorem}

\newtheorem{proposition}[theorem]{Proposition}
\newtheorem{remark}[theorem]{Remark}
\newtheorem{example}[theorem]{Example}
\newtheorem{definition}[theorem]{Definition}

\usetikzlibrary{arrows}

\usepackage{fouriernc}

\begin{document}
 \bigskip

\noindent{\Large
\begin{center}
Local $(2$-local$)$ Derivations and Automorphisms of low Dimensional $\omega $-Lie Superalgebras
\end{center}}

 \bigskip

\begin{center}

 {\bf
Malika Ait Ben Haddou \footnote{Moulay Ismail University, Faculty of Sciences.
Meknes, Morocco; \ m.aitbenhaddou@umi.ac.ma}, 
Abdelaziz Ben Yahya
\footnote{CRMEF of Beni Mellal-Khenifra
Khenifra, Morocco; \ yahya.abdelazizben@edu.umi.ac.ma }   \&
   Khadija El Idrissi \footnote{Moulay Ismail University Faculty of Sciences.
Meknes, Morocco; \ kh.elidrissi@edu.umi.ac.ma }   
   
}

\end{center}

\ 

\noindent {\bf Abstract:}
{\it  
The main purpose of this paper is to study local $(2$-local$)$ derivation, local $(2$-local$)$ automorphism, super-biderivation and super-commuting map of three and four dimensional non-Lie $\omega$-Lie superalgebras. We determine the classes of $\omega$-Lie superalgeras in which local $(2$-local$)$ derivation $(resp.$ an automorphism$)$ is a derivation $(resp. $ an automorphism$)$, we provide some explicite counterexamples showing that these properties do not hold in general for other classes.

\bigskip


 \bigskip


 
\tableofcontents

 \newpage

\section*{Introduction}
\hspace{0.2cm} The notion of local derivation and local automorphism was introduced independently by Kadison in \cite{Kad90} and Larson and Sourour in \cite{LS90}. In \cite{Kad90} Kadison showed that any continuous local derivation from a von Neumann algebra into the dual bimodule is a derivation. Larson and Sourour showed in \cite{LS90} that any local derivation $($invertible local automorphism$)$ in the algbera of all bounded linear operators on a Banach space is a derivation $($automorphism$)$. \\
The main problem in this area is to determine conditions under which a local $(2$-local$)$ derivation, $($resp. automorphism$)$ is in fact a derivation $($resp. automorphism$)$, see for instance \cite{O24} \cite{Wu2024}, another investigated question concerns the characterization of algebras that admit local $(2$-local$)$ derivation, $($resp. automorphism$)$ which are not derivation $($resp. automorphism$)$, see \cite{{AyupovArzikulov14}}, \cite{AyupovKud16a}, \cite{AyupovKud16b}.\\$~~$\\
On the other hand, recently the study of biderivations have been becoming an active research topic in Lie algebras, since its introduction in \cite{WYC11}, in the same paper the authors proved that every biderivation of finite dimentional simple Lie algebra over an algebraically closed field of characteristic zero is inner, biderivations are also connected to commuting maps, related to the same context many other important contributions can be found in \cite{BZ18}, \cite{HWX16}, \cite{WY13}. In $2015$ Xu and Wang in \cite{XW15} extended the notion of biderivation of Lie algebra to the super case called super-biderivation in the context of heisenberg superalgebra. Other several remarkable results in super-biderivations were investigated see, \cite{BL23}, \cite{FD17}, \cite{XWH16}, \cite{YT18}. \\$~~$\\
In 2007 Nurowski introduce in \cite{N07} the notion of $\omega $-Lie algebra, which is connected with the study of isoparametric hypersurfaces in Riemannian geometry $($see, \cite{BN05}, \cite{N08}$)$ \\$~~$\\
Zhou, Chen, Ma and Sun introduced the notion of $\omega $-Lie superlagebra in \cite{ZCM18} by introducing a $\mathbb{Z}_2$-graded structure. In fact $\omega$-Lie superalgebra is considered as a generalization of $\omega$-Lie algebra when $\mathfrak{g}_1=0$, and on the other hand it naturally generalize Lie superalgebra when $\omega =0$. In the same paper Zhou et al give a complete classification of $3$-dimensional and $4$-dimensional complex $\omega$-Lie superalgebras. Using this classification Zhou and Chen in \cite{ZC21} studed and classifed $Der(\mathfrak{g})$ and $Aut(\mathfrak{g})$ for any  three and four dimensional complex $\omega$-Lie superalgebra.
 \\$~~$\\
The theory of supervarieties and superalgebras constitutes an important area of modern mathematics. The growing interest in superalgebras is largely motivated by their applications in theoretical physics, particularly their role in providing a unified framework for bosonic and fermionic structures, as well as for internal and dynamical symmetries. Among supermanifolds, Lie supergroups and Lie superalgebras occupy a central position in the theory of supersymmetry. Consequently, the study of their structural properties and classification has become a significant topic in the theory of nonassociative algebras. As natural generalizations of Lie algebras, Lie superalgebras have attracted considerable attention and have been extensively investigated from both algebraic and physical perspectives. see  \cite{D18},\cite{KhudoyberdiyevMuratova24}, \cite{Varadarajan04}. \\$~~$\\
In this paper we study local $(2$-local$)$ derivation, local $(2$-local$)$ automorphism, super-biderivation and super-commuting map for any three and four dimensional $\omega$-Lie superalgebra.\\  Section $1$ is devoted to some necessary definitions and preliminary results for the $\omega$-Lie superalgebra.\\
 In section $2$, we prove that any local derivation on a three dimensional $\omega$-Lie superalgebra is a derivation, and we show that on $H$ not all $2$-local derivation is a derivation. In the four-dimensional case the same results hold for local derivation, except for $P_{2,1}$ and $S_k$ for which we provide some counterexamples, we also show that the fact that any $2$-local derivation is a derivation holds just for $M_k,Q$ and $P_{2,k}$. Then we establish that this property do not hold for the other classes by providing some counterexamples. \\
 In section $3$, we prove that any local automorphism on three and four dimensional $\omega$-Lie superalgebra is an automorphism, except $P_{2,1}$ and $S_k$. Moreover we prove that any $2$-local automorphism is an automorphim for dimension three and four exept $P_{1,k}$ for which a counterexample is given. \\
 In section $4$, we give a full description of super-biderivations of three and four dimensional $\omega$-Lie superalgebra.\\
 Finaly, in section $5$ we establish that any super-commuting map is a scalar multiple of the identity except for $P_{1,0}$. We deduce at the end that $Cent(\mathfrak{g}) =\{ \lambda Id /~~ \lambda \in \mathbb{C} \}$, for all $\mathfrak{g}$ $\omega$-Lie superalgebra of dimension three and four.

 \newpage
\section{Preliminaries}	
\begin{definition}[see, \cite{ZCM18}]
An $\omega$-Lie superalgebra $\mathfrak{g}$ is a $\mathbb{Z}_2$-graded vector space $\mathfrak{g}=\mathfrak{g}_0 \oplus \mathfrak{g}_1$ with a multiplication $[-,-] : \mathfrak{g} \times \mathfrak{g} \rightarrow \mathfrak{g}$ over $\mathbb{C}$ and a bilinear form $\omega: \mathfrak{g} \times \mathfrak{g} \rightarrow \mathbb{C}$, such that : \begin{enumerate}
\item $[\mathfrak{g}_\alpha, \mathfrak{g}_\beta] \subseteq \mathfrak{g}_{\alpha+\beta}, \quad \forall \alpha,\beta \in \mathbb{Z}_2,$
 \item $[x,y] = -(-1)^{|x||y|}[y,x],~~~~$ $($super skew-symmetric$)$
 \item   $(-1)^{|x||y|}[[y,z],x]+(-1)^{|y||z|}[[z,x],y]+(-1)^{|x||z|}[[x,y],z]=(-1)^{|x||y|}\omega(y,z)x +(-1)^{|y||z|}\omega(z,x)y +(-1)^{|z||x|}\omega(x,y)z,~~ $ $($super $\omega$-Jacobi identity$)$
    \item $\omega(\mathfrak{g}_{ 0},\mathfrak{g}_{ 1})=0,$ 
\end{enumerate}
for all $x,y,z\in \mathfrak{g}_0 \cup \mathfrak{g}_1$.
\end{definition}
\begin{theorem}[see, \cite{ZCM18}]
Any nontrivial $3$-dimensional $\omega$-Lie superalgebra $\mathfrak{g}=\mathfrak{g}_{0}\oplus \mathfrak{g}_{1}$ over $\mathbb{C}$, must be isomorphic to one of the following algebras:
\begin{enumerate}
\item $L_1 : [e_1,e_3]=0, \quad [e_2,e_3]=e_3,\quad [e_1, e_2]=e_2, \quad \omega(e_2,e_3)=\omega(e_1,e_3)=0, \quad \omega(e_1, e_2)=1$.
\item $L_2 : [e_1, e_2]=0, \quad [e_1,e_3]=e_2, \quad [e_2,e_3]=e_3, \quad \omega(e_1, e_2)=0, \quad \omega(e_1,e_3)=1, \quad\omega(e_2,e_3)=0$.
\item $A_\alpha : [e_1, e_2]=e_1, \quad [e_1,e_3]=e_1+e_2, \quad [e_2,e_3]=e_3+\alpha e_1, \quad \omega(e_1, e_2)=\omega(e_1,e_3)=0, \quad \omega(e_2,e_3)=-1$, where $\alpha \in \mathbb{C}$.
\item $B : [e_1, e_2]=e_2, \quad [e_1,e_3]=e_2+e_3, \quad [e_2,e_3]=e_1, \quad \omega(e_1, e_2)=\omega(e_1,e_3)=0, \quad \omega(e_2,e_3)=2$.
\item $C_\alpha : [e_1, e_2]=e_2, \quad [e_1,e_3]=\alpha e_3, \quad [e_2,e_3]=e_1, \quad \omega(e_1, e_2)=\omega(e_1,e_3)=0, \quad \omega(e_2,e_3)=1+\alpha$, where $ \alpha \neq 0, -1$.
\item $H : [e_1, e_2]=e_1, \quad [e_1,e]=e, \quad [e_2,e]=[e,e]=0, \quad \omega(e_1, e_2)=1, \quad  \omega(e,e)=0$.
 \end{enumerate}
  Where $e_1,\, e_2,\, e_3 \in \mathfrak{g}_{0},\,\,e \in \mathfrak{g}_{1},\,\, \alpha \in \mathbb{C}$.
\end{theorem}
\begin{theorem}[see, \cite{ZCM18}]
Any nontrivial non-Lie $4$-dimensional complex $\omega $-Lie superalgebra, must be isomorphic to one of the following algebras: \begin{enumerate}
      \item $P_{1,k} : [x_1, x_2] = x_2, \quad [x_2, x_3] = x_3, \quad [x_1, x_3] = [x_2, y] = [x_3, y] = [y, y] = 0, 
\\ \quad [x_1, y] = ky, \quad \omega(x_1, x_2) = 1, \quad \omega(y, y) = 0.$
    \item 
$N_k : [x_1, x_2] = 0, \quad [x_1, x_3] = x_2, \quad [x_2, x_3] = x_3, \quad [x_1, y] = ky, \quad [x_2, y] = y, \quad [x_3, y] = [y, y] = 0, \quad \omega(x_1, x_3) = 1, \quad \omega(y, y) = 0.$

\item 
$M_k : [x_1, x_2] = x_1, \quad [x_1, x_3] = x_1 + x_2, \quad [x_2, x_3] = kx_1 + x_3, \quad [x_3, y] = -y, \quad [x_1, y] = [x_2, y] = [y, y] = 0, \quad \omega(x_2, x_3) = -1, \quad \omega(y, y) = 0.$
\item 
$Q : [x_1, x_2] = x_2, \quad [x_1, x_3] = x_2 + x_3, \quad [x_2, x_3] = x_1, \quad [x_1, y] = 2y,
\quad [x_2, y] = [x_3, y] = [y, y] = 0, \quad \omega(x_2, x_3) = 2, \quad \omega(y, y) = 0.$
 \item
$P_{2,k} : [x_1, x_2] = x_2, \quad [x_1, x_3] = kx_3, \quad [x_2, x_3] = x_1, \quad [x_1, y] = (1 + k)y, \quad [x_2, y] = [x_3, y] = [y, y] = 0, \quad \omega(x_2, x_3) = 1 + k, \quad \omega(y, y) = 0, \quad k \neq 0, -1.$
\item 
$
S_k : [x_1, y_1] = ky_1 + y_2, \quad [x_2, y_1] = y_1, \quad [y_1, y_1] = [y_1, y_2] = [y_2, y_2] = 0, \quad [x_1, x_2] = x_2, \quad
[x_1, y_2] = ky_2, \quad [x_2, y_2] = y_2, \quad \omega(x_1, x_2) = 1, \quad \omega (y_1,y_1)=\omega(y_1, y_2) = \omega(y_2, y_2) = 0.$
\item 
$
T_k : [x_1, y_1] = (k-1)y_1, \quad [x_2, y_1] = y_1 + y_2, \quad [y_1, y_1] = [y_1, y_2] = [y_2, y_2] = 0, \quad [x_1, x_2] = x_2, \quad
[x_1, y_2] = ky_2, \quad [x_2, y_2] = y_2, \quad \omega(x_1, x_2) = 1, \quad  \omega (y_1,y_1)= \omega(y_1, y_2) = \omega(y_2, y_2) = 0.$
 \item 
$R_{t,k} : [x_1, y_1] = ty_1, \quad [x_2, y_1] = y_1, \quad [y_1, y_1] = [y_1, y_2] = [y_2, y_2] = 0, \quad [x_1, x_2] = x_2, \quad
[x_1, y_2] = ky_2, \quad [x_2, y_2] = y_2, \quad \omega(x_1, x_2) = 1, \quad   \omega (y_1,y_1)= \omega(y_1, y_2) = \omega(y_2, y_2) = 0.$

\end{enumerate}
Where \( x_1, x_2, x_3 \in \mathfrak{g}_0, \, y_1, y_2 \in \mathfrak{g}_1, \, k, t \in \mathbb{C}. \)
\end{theorem}
\begin{definition}
Let $(\mathfrak{g},[-,-])$ be an $\omega$-Lie superalgebra. A linear map $D : \mathfrak{g} \rightarrow \mathfrak{g}$ is called derivation of degree $\alpha \in \mathbb{Z}_2$, if:
\begin{enumerate}
\item $D(\mathfrak{g}_\beta)\subset \mathfrak{g}_{\beta +\alpha},~~ \forall \beta \in \mathbb{Z}_2$
\item $D([x,y])=[D(x),y]+(-1)^{\alpha |x|}[x,D(y)]$
\end{enumerate}
for all $x,y \in \mathfrak{g}_0 \cup \mathfrak{g}_1$.
\end{definition}
We denote the set of all derivations of degree $\alpha$ by $Der_\alpha(\mathfrak{g})$. Therefore $Der(g)=Der_0 (\mathfrak{g})\oplus Der_1(\mathfrak{g})$ the set of all derivations of $\mathfrak{g}$ equipped with the Lie-super commutator is a subalgebra of $End(\mathfrak{g})$.
\begin{definition}
Let $(\mathfrak{g},[-,-])$ be an $\omega$-Lie superalgebra. An even linear map $\phi : \mathfrak{g} \rightarrow \mathfrak{g}$ is called an automorphism of $\mathfrak{g}$ if: $$\phi([x,y])=[\phi(x),\phi(y)], ~~\forall x,y \in \mathfrak{g}.$$
$Aut(\mathfrak{g})$ is the set of all automorphisms of $\mathfrak{g}$.
\end{definition}
The following table recall the general forms of derivations and automorphisms of each class of three and four dimensional non-Lie$\omega$-Lie superalgebra, obtained in \cite{ZC21}.
\begin{table}[H]
\centering
\renewcommand{\arraystretch}{1.5}
\resizebox{0.8\textwidth}{!}{%
\begin{tabular}{|c|c|c|c|}
\hline
\textbf{$\mathfrak{g}$} &
\textbf{$Dim(\mathfrak{g})$} &
\textbf{$Der(\mathfrak{g})$} &
\textbf{$Aut(\mathfrak{g})$} \\
\hline

$H$
&
$3$
&
$ \left\lbrace \displaystyle
\begin{pmatrix}
0&0&0\\
0&0&0\\
b&b&a
\end{pmatrix},
~~a,b \in \mathbb{C} \right\rbrace$
&
$\left\lbrace \displaystyle
\begin{pmatrix}
1&0&0\\
0&1&0\\
0&0&a
\end{pmatrix},
~~a\in \mathbb{C} \right\rbrace$
\\
\hline

$P_{1,1}$
&
$4$

&
$\displaystyle \left\lbrace 
\begin{pmatrix}
0 & 0 & 0 & 0 \\
0 & 0 & 0 & 0 \\
a & -a & b & 0 \\
e & f & 0 & c
\end{pmatrix},
~~a,b,c,e,f \in \mathbb{C} \right\rbrace$
&
$\displaystyle \left\lbrace
\begin{pmatrix}
1 & 0 & 0 & 0 \\
0 & 1 & 0 & 0 \\
a & -a & b & 0 \\
0 & 0 & 0 & c
\end{pmatrix},
~~b \neq 0, ~c\neq0\right\rbrace$
\\

\hline

$P_{1,k}~(k \neq 1)$
&
$4$

&
$ \left\lbrace \displaystyle
\begin{pmatrix}
0 & 0 & 0 & 0 \\
0 & 0 & 0 & 0 \\
a & -a & b & 0 \\
e & 0 & 0 & c
\end{pmatrix},
~~a,b,c,e \in \mathbb{C} \right\rbrace$
&
$\left\lbrace  \displaystyle
\begin{pmatrix}
1 & 0 & 0 & 0 \\
0 & 1 & 0 & 0 \\
a & -a & b & 0 \\
0 & 0 & 0 & c
\end{pmatrix},
~~b \neq 0, ~c\neq0 \right\rbrace$
\\
\hline
$N_{0}$
&
$4$

&
$\left\lbrace \displaystyle
\begin{pmatrix}
a & 0 & 0 & 0 \\
0 & 0 & 0 & 0 \\
0 & 0 & -a & 0 \\
0 & 0 & b & c
\end{pmatrix},
~~a,b,c \in \mathbb{C} \right\rbrace$
&
$\left\lbrace \displaystyle
\begin{pmatrix}
a & 0 & 0 & 0 \\
0 & 1 & 0 & 0 \\
0 & 0 & 1/a & 0 \\
0 & 0 & 0 & b
\end{pmatrix},
~~a \neq 0, ~b\neq0 \right\rbrace$
\\
\hline
$N_{k}~(k\neq 0)$
&
$4$

&
$\left\lbrace \displaystyle
\begin{pmatrix}
0 & 0 & 0 & 0 \\
0 & 0 & 0 & 0 \\
0 & 0 & 0 & 0 \\
k^2b & kb & b & a
\end{pmatrix},
~~a,b,c \in \mathbb{C} \right\rbrace$
&
$\left\lbrace \displaystyle
\begin{pmatrix}
a & 0 & 0 & 0 \\
0 & 1 & 0 & 0 \\
0 & 0 & 1 & 0 \\
0 & 0 & 0 & a
\end{pmatrix},
~~a \neq 0 \right\rbrace$
\\
\hline
$M_{k}$
&
$4$

&
$\left\lbrace \displaystyle
\begin{pmatrix}
0 & 2a & a & 0 \\
0 & 0 & 2a & 0 \\
0 & 0 & 0 & 0 \\
0 & 0 & 0 & b
\end{pmatrix},
~~a,b \in \mathbb{C} \right\rbrace$
&
$ \left\lbrace \displaystyle
\begin{pmatrix}
1 & a & (a^2+a)/2 & 0 \\
0 & 1 & a & 0 \\
0 & 0 & 1 & 0 \\
0 & 0 & 0 & b
\end{pmatrix},
~~b\neq0 \right\rbrace$
\\
\hline
$Q$
&
$4$

&
$\left\lbrace \displaystyle
\begin{pmatrix}
0 & 0 & 0 & 0 \\
0 & 0 & a & 0 \\
0 & 0 & 0 & 0 \\
0 & 0 & 0 & b
\end{pmatrix},
~~a,b \in \mathbb{C} \right\rbrace$
&
$\left\lbrace \displaystyle
\begin{pmatrix}
1 & 0& 0 & 0 \\
0 & 1 & a & 0 \\
0 & 0 & 1 & 0 \\
0 & 0 & 0 & b
\end{pmatrix},
~~b\neq0 \right\rbrace$
\\
\hline
$P_{2,1}$
&
$4$
&
$\left\lbrace \displaystyle
\begin{pmatrix}
0 & 0 & 0 & 0 \\
0 & a & c & 0 \\
0 & e & -a & 0 \\
0 & 0 & 0 & b
\end{pmatrix},
~~a,b,c,e \in \mathbb{C} \right\rbrace$
&
$\left\lbrace \displaystyle
\begin{pmatrix}
1 & 0 & 0 & 0 \\
0 & a & b & 0 \\
0 & e & f & 0 \\
0 & 0 & 0 & h
\end{pmatrix},
~~\begin{vmatrix}
a & b\\
e & f
\end{vmatrix}=1 \right\rbrace$
\\
\hline

\end{tabular}
}
\caption{Derivations and automorphisms of $\omega$-Lie superalgebras.}
\label{tab1:DerAut}
\end{table}

\begin{table}[H]
\centering
\renewcommand{\arraystretch}{1.5}
\resizebox{0.8\textwidth}{!}{%
\begin{tabular}{|c|c|c|c|}
\hline
\textbf{$\mathfrak{g}$} &
\textbf{$Dim(\mathfrak{g})$} &
\textbf{$Der(\mathfrak{g})$} &
\textbf{$Aut(\mathfrak{g})$} \\
\hline
$P_{2,k}~(k \neq 1)$
&
$4$
&
$\left\lbrace \displaystyle
\begin{pmatrix}
0 & 0 & 0 & 0 \\
0 & a & c & 0 \\
0 & e & -a & 0 \\
0 & 0 & 0 & b
\end{pmatrix},
~~a,b,c,e \in \mathbb{C}\right\rbrace$
&
$\left\lbrace \displaystyle
\begin{pmatrix}
1 & 0 & 0 & 0 \\
0 & a & 0 & 0 \\
0 & 0 & 1/a & 0 \\
0 & 0 & 0 & b
\end{pmatrix},
~~a \neq 0, b \neq 0
\right\rbrace$
\\
\hline
$T_{k}$
&
$4$
&
$ \left\lbrace \begin{pmatrix}
0 & 0 & 0 & 0\\
0 & 0 & 0 & 0\\
(k-2)c & c & a & 0\\
(k-1)b-(k-2)c & b & 0 & a
\end{pmatrix},
~~a,b,c\in \mathbb{C}\right\rbrace$
&
$\left\lbrace \displaystyle
\begin{pmatrix}
1 & 0 & 0 & 0\\
0 & 1 & 0 & 0\\
0 & 0 & a & 0\\
0 & 0 & 0 & a
\end{pmatrix},
~~a\neq 0 \right\rbrace$
\\
\hline
$R_{k,k}~(k \neq 1)$
&
$4$
&
$\left\lbrace\displaystyle
\begin{pmatrix}
0 & 0 & 0 & 0\\
0 & 0 & 0 & 0\\
(k-1)f & f & a & e\\
(k-1)h & h & c & b
\end{pmatrix},
~~a,b,c,e,f,h \in \mathbb{C}\right\rbrace$
&
$\left\lbrace \displaystyle
\begin{pmatrix}
1 & 0 & 0 & 0\\
0 & 1 & 0 & 0\\
0 & 0 & a & b\\
0 & 0 & e & f
\end{pmatrix},
~~\begin{vmatrix}
a & b\\
e & f
\end{vmatrix}\neq 0 \right\rbrace$
\\
\hline
$R_{t,k}$
&
$4$
&
$\left\lbrace \begin{pmatrix}
0 & 0 & 0 & 0\\
0 & 0 & 0 & 0\\
(t-1)f & f & a & 0\\
(k-1)h & h & 0 & b
\end{pmatrix},
~~a,b,f,h\in \mathbb{C}\right\rbrace$
&
$\left\lbrace \displaystyle
\begin{pmatrix}
1 & 0 & 0 & 0\\
0 & 1 & 0 & 0\\
0 & 0 & a & 0\\
0 & 0 & 0 & b
\end{pmatrix},
~~a\neq 0,~b \neq 0\right\rbrace$
\\
\hline
$S_1$
&
$4$
&
$\left\lbrace \begin{pmatrix}
0 & 0 & 0 & 0\\
0 & 0 & 0 & 0\\
0 & c & a & 0\\
c & e & b & a
\end{pmatrix},
~~a,b,c,e\in \mathbb{C}\right\rbrace$
&
$\left\lbrace\displaystyle
\begin{pmatrix}
1 & 0 & 0 & 0\\
0 & 1 & 0 & 0\\
0 & 0 & a & 0\\
0 & 0 & b & a
\end{pmatrix},
~~a\neq 0,~b \neq 0 \right\rbrace$
\\
\hline
$S_k~(k \neq 1)$
&
$4$
&
$\left\lbrace \begin{pmatrix}
0 & 0 & 0 & 0\\
0 & 0 & 0 & 0\\
(k-1)c & c & a & 0\\
e & \dfrac{e-c}{k-1} & b & a
\end{pmatrix},
~~a,b,c,e\in \mathbb{C} \right\rbrace$
&
$\left\lbrace \displaystyle
\begin{pmatrix}
1 & 0 & 0 & 0\\
0 & 1 & 0 & 0\\
0 & 0 & a & 0\\
0 & 0 & b & a
\end{pmatrix},
~~a\neq 0,~b \neq 0 \right\rbrace$
\\
\hline

\end{tabular}
}
\caption{Derivations and automorphisms of the $\omega$-Lie superalgebras.}
\label{tab2:DerAut}
\end{table}

 Throughout this section $\mathfrak{g} $ will be denoted by an $\omega$-Lie superalgebra.
 \section{Local $(2$-local$)$ derivations}
 In this section we study local $(2$-local$)$ derivation of the three and four dimensional $\omega$-Lie superalgebra. 
 \subsection{Local derivations}
 \begin{definition}
A linear map $D$ is called local derivation, if for all $x \in \mathfrak{g} $ there exists a derivation $D_x$ such that $D(x)=D _x (x)$.
\end{definition}
The two following propositions are the main results of this section.
\begin{proposition}
Every local derivation of the $\omega$-Lie superalgebra $H$ is a derivation.
 \end{proposition}

 \begin{proof}
  Let $\Delta$ be a local derivation of $H$, and let
 $Mat_{\Delta}=\begin{pmatrix}
a_{11}&a_{12} &a_{13}\\
a_{21}& a_{22}& a_{23} \\
a_{31}& a_{32}& a_{33}
\end{pmatrix}$
be the matrix of $\Delta$.\\

By definition, for any $x\in H$ there exists a derivation $D_{x}$ such that $\Delta(x)=D_{x}(x)$.\\
 For $x=e_{i},\,i=1,\,2,\,3$, we have
 \begin{equation}\label{eq1}
   a_{11}=0,\,a_{21}=0,\, a_{12}=0,\,a_{22}=0,a_{13}=0,\,a_{23}=0.
 \end{equation}
   For $x=e_{1}-e_{2}$, we have
 \begin{equation}\label{eq1}
   a_{31}=a_{32}.
 \end{equation}
  Therefore,  $\Delta$ is a derivation.
 \end{proof}
 In \cite{O24}, the author studied local derivation on three dimensional $\omega$-Lie algebra, however the paper did not discuss the case of $C_1$. The following example show that in this classe not every local derivation is a derivation.
 \begin{example}
 Consider \[  \Delta = 
\begin{pmatrix}
0 & 0 & 0  \\
0 & 1 & 1 \\
0 & 1 & 1 
\end{pmatrix}. \]
It is clear that $\Delta$ is not a derivation on $C_1$. In the other hand $\Delta$ is a local derivation, in fact for $x=\alpha_1 e_1 +\alpha_2 e_2+\alpha_3 e_3$. If $\alpha_2 \neq 0 $ then for $a=c=1$ and $b=\frac{\alpha_2 +2 \alpha_3}{\alpha _2}$, we have $\Delta (x)=D_x(x) \in Der(C_1)$. If $\alpha_2=0 $, we have $\Delta (x)=D_x(x) \in Der(C_1)$, for $c=-a=1$ and $b \in \mathbb{C}$.
 \end{example}
 Since $C_1$ is a simple $\omega$-Lie algebra, we can deduce the following remark. 
 \begin{remark}\label{rmqoubba}
 Contrary to the case of simple Lie algebra, simple $\omega$-Lie algebra $($in particular $\omega$-Lie superalgebra$)$ may have a local derivation that not a derivation.
 \end{remark}
 \begin{proposition}
     Every local derivation on $P_{1,k},~~N_k ,~~ M_k ,~~ Q,~~T_k, ~~R_{t,k},$ for all $t,k \in \mathbb{C}$ and $P_{2,k},$ for all $k \in \mathbb{C}\setminus \{1\}$   is a derivation.
 \end{proposition}
 \begin{proof}
  Let $\Delta$ be a local derivation of $R_{t,k},~t\neq k,$ then for all $x\in R_{t,k},~ t\neq k$ there exists a derivation $D_x$, such that $\Delta(x)=D_x(x)$. 
    Let $Mat_\Delta =(a_{ij})_{1 \leq i,j \leq 4}$ be the matrix of $\Delta$. According to the Table \ref{tab2:DerAut},  the derivation $D_x$ has the following form: \[  D_x = 
\begin{pmatrix}
0 & 0 & 0 & 0 \\
0 & 0 & 0 & 0 \\
(t-1)f_x & f_x & a_x & 0 \\
(k-1)h_x & h_x & 0 & b_x
\end{pmatrix}, \]
then for $x=e_1$ we have $a_{11}=a_{21}=0$, for $x=e_2$ we have $a_{12}=a_{22}=0$ for $x=e_3$ we get $a_{13}=a_{23}=a_{43}=0$ for $x=e_4$ we find $a_{14}=a_{24}=a_{34}=0$, if we take $x=e_1-(t-1)e_2$, then $a_{31}=(t-1)a_{32}$, for $x=e_1-(k-1)e_2$ then we obtain $a_{41}=(k-1)a_{42}$. Which gives $\Delta \in Der(R_{t,k})$.\\
  Using the same method to $P_{1,k},~~N_k ,~~ M_k ,~~ Q,~~R_{k,k},~~\forall t,k \in \mathbb{C}$ and $P_{2,k} ~ k\neq 1 $ we get a similar result.
 \end{proof}
  \begin{proposition}
   On $P_{2,1}$ and $S_k$ not all local derivations are derivations.
  \end{proposition}
  \begin{proof}
  To illustate this fact, we provide some counterexamples.
  \begin{itemize}
\item  On $P_{2,1}$. Consider the following example:\[  \Delta = 
\begin{pmatrix}
0 & 0 & 0 & 0 \\
0 & 1 & 1 & 0 \\
0 & 1 & 1 & 0 \\
0 & 0 & 0 & b
\end{pmatrix}. \] One can see easly that $\Delta$ is not a derivation on $P_{2,1}$, now we prove that $\Delta$ is a local derivation, let $x \in P_{2,1}$, with $x=\alpha_1 x_1 +\alpha_2 x_2 +\alpha_3 x_3 +\alpha_4 y $, then $\Delta (x) =D_x(x)$ such that \[  D_x = 
\begin{pmatrix}
0 & 0 & 0 & 0 \\
0 & a & c & 0 \\
0 & e & -a & 0 \\
0 & 0 & 0 & b
\end{pmatrix}, \] for which, if $\alpha_2 \neq 0$ and $\alpha_3 \neq 0$ we set, $e=\frac{\alpha_2 + \alpha _3}{\alpha_2}$, $c= \frac{\alpha_2 + \alpha _3}{\alpha_3}$ and $a=0$. If $\alpha_2 =0 $ and  $\alpha_3 \neq  0$ we take $c=1$, $a= -1$ and $e\in \mathbb{C}$. If $\alpha_2 \neq 0 $ and  $\alpha_3 = 0$ we choose, $a=e= 1$ and $c \in \mathbb{C} $. 
 \item 
 On $S_{1}$. Take the following example: \[  \Delta = 
\begin{pmatrix}
0 & 0 & 0 & 0 \\
0 & 0 & 0 & 0 \\
0 & -1 & -1 & 0 \\
1 & 1 & 1 & 0
\end{pmatrix}. \] It is clear that $\Delta$ is not a derivation on $S_{1}$, now we prove that $\Delta$ is a local derivation. Let $x \in S_1$ with $x=\alpha_1 x_1 +\alpha_2 x_2 +\alpha_3 y_1 +\alpha_4 y_2 $, then $\Delta (x) =D_x(x)$ such that if $\alpha _3 \neq 0$ then $c=a=-1$, $e=1$ and $b= \frac{2 \alpha_1 +  \alpha _3 + \alpha_4 }{\alpha_3}$.
If $\alpha_3 =0$ and $\alpha_4 \neq 0$ we take $c=-1$, $e=1$, $a= \frac{2 \alpha_1}{\alpha_4}$ and $b \in \mathbb{C}$. If $\alpha_3 = \alpha_4=0$ and $\alpha_2 \neq 0$ $c=-1, e=\frac{2 \alpha_1 + \alpha_2}{\alpha_2}$ and $ a,b \in \mathbb{C}$. If $\alpha_3 = \alpha_4= \alpha_2 =0$ we take $c=1$, and $a,b,e \in \mathbb{C}$.
\item On $S_{k}$ for all $k\neq 1$. Consider the following example: \[  \Delta = 
\begin{pmatrix}
0 & 0 & 0 & 0 \\
0 & 0 & 0 & 0 \\
k-1 & 1 & 1 & 0 \\
-1 & \frac{-2}{k-1} & 1 & -1
\end{pmatrix}, \] it is clear that $\Delta$ is not a derivation on $S_{k}$ for all $k \neq 1$ , now we prove that $\Delta$ is a local derivation. Let $x \in S_k$, $x=\alpha_1 x_1 +\alpha_2 x_2 +\alpha_3 y_1 +\alpha_4 y_2 $, hence $\Delta (x) =D_x(x)$ such  if $\alpha_3 \neq 0$ then we take $a=c=1, ~e=-1$ and $b= \frac{\alpha _3 -2 \alpha _4}{\alpha_3}$. If $\alpha _3 =0$ then we take $c=1, ~a=e=-1$ and $b \in \mathbb{C}$.  \end{itemize}
\end{proof}
\begin{remark}
We remark that $P_{2,1}$ is a perfect $\omega $-Lie superalgebra, therefore this prove that in perfect $\omega $-Lie superalgebra not all local derivation is a derivation.
\end{remark}
\subsection{$2$-Local derivations}
\begin{definition}
Let $\mathfrak{g}$ be an $\omega$-Lie superalgebra. A $($not necessary linear$)$ map $\Delta : \mathfrak{g}\rightarrow \mathfrak{g}$ is called $2$-local derivation, if for any $x,y \in \mathfrak{g}$ there exists a derivation $D_{x,y} \in Der(\mathfrak{g})$ such that $\Delta(x)=D_{x,y}(x)$ and $\Delta(y)=D_{x,y}(y)$.
\end{definition}
The following two propositions are the main results of this section.
\begin{proposition}
On $H$ not every $2$-local derivation is a derivation.
\end{proposition}
\begin{proof}
Let us consider this non linear map on $H$:$$\phi(x)=f(\alpha_1+\alpha _2, \alpha_3)e_3,$$
for all $x= \alpha_1 e_1+\alpha_2e_2+\alpha_3e_3 \in \mathfrak{g}$ such that $f: \mathbb{C}^2 \longrightarrow \mathbb{C} $ defined by: $$f(\lambda_1, \lambda_2 )= \begin{cases}
\dfrac{\lambda_1^2}{ \lambda_2}, & \text{si }  \lambda_2 \neq 0,\\[2mm]
0, & \text{si }  \lambda_2=0.
\end{cases}$$
Now we will prove that $\phi$ is a $2$-local derivation. Define a derivation $D$ on $H$ by, $D(x)=(\alpha_1 b+\alpha_2 b +\alpha_1 a) e_3$. The purpose is to show that for all $x= \alpha_1 e_1+\alpha_2e_2+\alpha_3e_3$ and $y= \alpha_1' e_1+\alpha_2'e_2+\alpha_3'e_3$, $$\phi(x)=D(x) ~~and ~~\phi(y)=D(y), $$ it turns out to find the appropriate $a,b \in \mathbb{C}$. The two previous equalities give rise to this system: 
\[
\begin{cases}
(\alpha_1  +\alpha_2 )b+\alpha_3a=f(\alpha_1  +\alpha_2, \alpha_3 )\\
(\alpha_1'  +\alpha_2' )b+\alpha_3'a=f(\alpha_1'  +\alpha_2', \alpha_3' ),
\end{cases}
\]
Since $f$ is a homogenous function then the above system has a solution. In fact if $\begin{vmatrix}
\alpha_1  +\alpha_2 & \alpha_3\\
\alpha_1'  +\alpha_2' & \alpha_3'
\end{vmatrix} \neq 0,$ then the system has a solution, if not then there exists $\lambda \in \mathbb{C}\backslash \lbrace 0 \rbrace$ such that $(\alpha_1  +\alpha_2 ,\alpha_3)=\lambda(\alpha_1'  +\alpha_2' ,\alpha_3') $, since $$f(\alpha_1  +\alpha_2 ,\alpha_3)=f( \lambda(\alpha_1'  +\alpha_2', \alpha_3' ))= \lambda f(\alpha_1'  +\alpha_2', \alpha_3' ),$$ then the two equations of the system are the same, thus there is multiple solutions. Which prove that $\phi$ is a $2$-local derivation.
\end{proof}
\begin{proposition}
Any $2$-local derivation on $M_k,~Q,~P_{2,k}$ where $k \in \mathbb{C}$, is a derivation.
\end{proposition}
 \begin{proof}
 Let $\phi$ be a $2$-local derivation on $M_k$, then for all $u= \alpha_1 x_1+\alpha_2 x_2+ \alpha_3 x_3+ \alpha_4 y \in M_k $ there exists $\phi_{u,x_3},\phi_{u,y} \in Der(M_k)$, according to table \ref{tab1:DerAut} the matrices $Mat_{\phi_{u,x_3}},~(resp.~Mat_{\phi_{u,y}})$ of $\phi_{u,x_3},~(resp. ~\phi_{u,y} )$, has the following form \[  Mat_{\phi_{u,x_3}} = 
\begin{pmatrix}
0 & 2a_{u,x_3} & a_{u,x_3} & 0  \\
0 & 0 & 2a_{u,x_3} & 0 \\
0 & 0 & 0 & 0 \\
0 & 0 & 0 & b_{u,x_3}
\end{pmatrix}, ~~~Mat_{\phi_{u,y}} = 
\begin{pmatrix}
0 & 2a_{u,y} & a_{u,y} & 0  \\
0 & 0 & 2a_{u,y} & 0 \\
0 & 0 & 0 & 0 \\
0 & 0 & 0 & b_{u,y}
\end{pmatrix}. \]
                   Then for all $u' \in   M_k$     $$ \phi(x_3)=\phi_{u,x_3}(x_3)=\phi_{u',x_3}(x_3) ~~~\Rightarrow ~~~ a_{u,x_3}=a_{u',x_3}$$
                            $$ \phi(y)=\phi_{u,y}(y)=\phi_{u',y}(y) ~~~\Rightarrow ~~~b_{u,y}=b_{u',y}$$
  Hence  $a_{u,x_3}=a_{y,x_3}$ and  $b_{u,y}=b_{y,x_3}$. Therefore if $\alpha _4=0$ then  $$\phi(u)=\phi _{u,x_3}(u)= \phi_{y,x_3}(u).$$ If $\alpha_4 \neq 0$, since $\phi_{u,x_3}(u)=\phi_{u,y}(u)$, then we get $b_{u,y}=b_{u,x_3}=b_{y,x_3}$, this leads to $$\phi(u)=\phi_{y,x_3}(u)$$ then we obtain that $\phi$ is a derivation on $M_k,~ k \in \mathbb{C}$.\\
  The proof of the other cases is analogous.
 \end{proof}
\begin{proposition}
  On $P_{1,k}$, for all $k \in \mathbb{C}$ not every $2$-local derivation is a derivation. 
  \end{proposition}
  \begin{proof}
 Consider for example $\Delta: P_{1,k}\rightarrow P_{1,k}$ defined by: $$\Delta(u)=g(\alpha_1  -\alpha_2, \alpha_3 )x_3 +g(\alpha_1, \alpha_4 )y$$ for all $u= \alpha_1 x_1 + \alpha_2 x_2+ \alpha_3 x_3 + \alpha_4 y \in P_{1,k}$, such that $g: \mathbb{C}^2 \longrightarrow \mathbb{C} $ defined by:$$g(\lambda_1, \lambda_2 )= \begin{cases}
\dfrac{\lambda_1^2}{\lambda_2}, & \text{si } \lambda_2 \neq 0,\\[2mm]
0, & \text{si } \lambda_2=0.
\end{cases}$$
\\It is clear that $\Delta$ is not a derivation because it is not linear. Let's prove that $\Delta$ is a $2$-local derivation. Define a linear operator $D$ on $P_{1,k}$ by: $$D(u)=(\alpha_1 a -\alpha_2 a+\alpha_3b)x_3+(\alpha_1 e +\alpha_3 f+ \alpha_4 c)y,$$
our goal is to prove that 
$\Delta(u)=D(u)$ and $\Delta(v)=D(v)$,
 for all $v= \alpha_1' x_1 + \alpha_2' x_2+ \alpha_3' x_3 + \alpha_4' y \in P_{1,k}$. Establish this equalities remains to find $a,b,c,e$ and $f$. Using the two above equalities, and by taking $f=0$, we obtain these two systems  \[
\begin{cases}
(\alpha_1  -\alpha_2 )a+\alpha_3b=g(\alpha_1  -\alpha_2, \alpha_3 )\\
(\alpha_1'  -\alpha_2' )a+\alpha_3b=g(\alpha_1'  -\alpha_2', \alpha_3' ),
\end{cases}
\qquad
\begin{cases}
\alpha_1 e + \alpha_4 c=g(\alpha_1, \alpha_4 ),\\
\alpha_1' e + \alpha_4' c=g(\alpha_1', \alpha_4' )
\end{cases}
\] Since $f$ is a homogeneous function then each system has a solution, consequently $\Delta$ is a $2$-local derivation on $P_{1,k}$ that is not a derivation. 
\end{proof}
\begin{proposition}
On $N_k,~~R_{t,k}$ and $S_k$, for all $k \in \mathbb{C}$ not every $2$-local derivation is a derivation.
\end{proposition}
\begin{proof}
We provide counterexamples of the cases of $N_k,~~R_{t,k}$ and $S_k$, for all $k \in \mathbb{C}$, the verification is similar to the case of $P_{1,k}$.
\begin{itemize}
\item  On $N_0$. Consider $\Delta: N_0\rightarrow N_0$ defined by: $$\Delta(u)=\alpha_1 x_1-\alpha_3x_3+g(\alpha_3,\alpha_4)y,$$ 
 for all $u=\alpha_1x_1+\alpha_2x_2+\alpha_3x_3+\alpha_4y$.
 \item  On $N_k , ~k\neq 0$. Consider $\Delta: N_k\rightarrow N_k$ defined by: $$\Delta(u)=g(\alpha_1 k^2+\alpha_2k +\alpha_3,\alpha_4)y,$$ 
 for all $u=\alpha_1x_1+\alpha_2x_2+\alpha_3x_3+\alpha_4y$.
 \item On $R_{t,k}$. Consider $\Delta: R_{t,k}\rightarrow R_{t,k}$ defined by: $$\Delta(u)=g((t-1)\alpha_1 -\alpha_2,\alpha_3)y_1+g((k-1)\alpha_1 -\alpha_2,\alpha_4)y_2,$$ 
   for all $u=\alpha_1x_1+\alpha_2x_2+\alpha_3y_1+\alpha_4y_2$.
 \item On $S_1$. Consider $\Delta: S_1\rightarrow S_1$ defined by: $$\Delta(u)=g(\alpha_2,\alpha_3)y_2.$$
\item On $S_k,~ k\neq1 $. Consider $\Delta: S_k\rightarrow S_k$ defined by: $$\Delta(u)=g(\alpha_1+\dfrac{\alpha_2}{k-1},\alpha_3)y_2,$$
 for all $u=\alpha_1x_1+\alpha_2x_2+\alpha_3y_1+\alpha_4y_2$.
   \end{itemize}
\end{proof}
\begin{remark}
The characterization of $2$-local derivation is established for all the classes of three and four dimensional $\omega$-Lie superalgebra, except for the class $T_k$, it remains an open question and  requires further investigation, to determine whether every $2$-local derivation on $T_k$ is a derivation.
\end{remark}
\section{Local $(2$-Local$)$ automorphisms}
In this section we study local $(2$-local$)$ automorphism  on the three and four dimensional $\omega$-Lie superalgebra. We will pove for some classes that any local automorphism is an automorphism and any $2$ local automorphism is an automorphism.
\subsection{Local automorphisms }
\begin{definition}
    A linear isomorphism $\phi$ is called local automorphism, if for all $x \in \mathfrak{g} $ there exists an automorphism $\phi _x$ such that $\phi (x)=\phi _x (x)$.
\end{definition}
 \begin{proposition}\label{autl1}
 $\phi $ is a local automorphism of the $\omega$-Lie superalgebra $H$ if and only if  $\phi$ is an automorphism.
\end{proposition}
\begin{proof}
Let $\phi$ be a local automorphism of $H$ and let
 $Mat_{\phi}=\begin{pmatrix}
a_{11}&a_{12} &a_{13}\\
a_{21}& a_{22}& a_{23} \\
a_{31}& a_{32}& a_{33}
\end{pmatrix}$
be the matrix of $\phi$.\\
By definition, for any $x\in H$ there exists an automorphism $\phi_{x}$ such that $\phi(x)=\phi_{x}(x)$.\\
 For $x=e_{i},\,i=1,\,2,\,3$, we have
 \begin{equation}\label{eq.aut1}
   a_{21}=0,\,a_{31}=0,\, a_{12}=0,\,a_{32}=0,a_{13}=0,\,a_{23}=0,\,a_{11}=1,\,a_{22}=1, \, a_{33}\neq 0.
 \end{equation}

  Therefore,  $\phi$ is an automorphism.
\end{proof}
In addition to local derivation, the author also studied in \cite{O24} local automorphisms on three dimensional $\omega$-Lie algebras, however also the paper did not discuss the case of $C_1$. The following example show that in this classe not all local automorphism is an automorphism.
 \begin{example}
 Consider \[ \phi =\begin{pmatrix}
1 & 0 & 0  \\
0 & 1 & 1 \\
0 & 0 & -1 
\end{pmatrix}, \]
it is clear that $\phi$ is not an automorphism of $C_1$, let us prove that $\phi$ is a local automorphism of $C_1$. The for $x= \alpha _1 e_1 +\alpha_2 e_2 +\alpha_3 e_3$. If $\alpha_2 + \alpha _3 \neq 0$ then we have $ \phi(x)= \phi_x(x)$ such that $\phi_x \in Aut(C_1)$ by taking $a=c=1$, $b=\frac{\alpha_2 - \alpha _3 }{\alpha _2 +\alpha _3}$ and $d=\frac{-2 \alpha_3}{\alpha _2 +\alpha _3}$. If $\alpha_2 + \alpha _3 = 0$, and $\alpha _2 \neq0$ then we take $a=c=b=-1$ and $d=0$, if $\alpha_2=0$, we take $a=b=-c=-1$ and $d=0$, it follows that $\phi$ is a local automorphism of $C_1$ that is not an automorphism.
 \end{example}
 Just like Remark \ref{rmqoubba} we can deduce the following:
 \begin{remark}
 Contrary to the case of simple Lie algebra. Simple $\omega$-Lie algebra $($in particular simple $\omega$-Lie superalgebra$)$ may have a local automorphism that is not an automorphism.
 \end{remark}
\begin{proposition}
    Every local automorphism on $P_{1,k}$, $N_k$, $M_k,$ $Q$, $T_k,$ $R_{t,k}$ $~\forall k,t \in \mathbb{C}$ and $ P_{2,k},~~ \forall k \in \mathbb{C}\setminus \{1\}$ is an automorphism.
\end{proposition}

\begin{proof}
We present the proof of the theorem for $M_k$, the remaining cases can be treated in a similar way.\\
   Let $\phi$ be a local automorphism of $M_k$, then $Mat_\phi =(a_{ij})_{1\leqslant i,j \leqslant 4}$, as for all $x \in M_k$ there exists an automorphism $\phi_x$ such that $\phi(x)=\phi_x(x)$, therefore according to  Table \ref{tab1:DerAut}, $Mat \phi_x$ has the following form: \[ Mat \phi _x = 
\begin{pmatrix}
1 & a_x & (a_x^2+a_x)/2 & 0 \\
0 & 1 & a_x & 0 \\
0 & 0 & 1 & 0 \\
0 & 0 & 0 & b_x
\end{pmatrix}, ~ with~~ b_x \neq0\] since $\phi$ is a local automorphism then for $x=e_1 $ we have $a_{11}=1$ and $a_{21}=a_{31}=a_{41}=0$, for $x=e_2$ we have $a_{22}=1$, and $a_{32}=a_{42}=0$, for $x=e_3$ we have $a_{13}=\frac{a_{23}^2+a_{23}}{2}$, $a_{33}=1$ and $a_{43}=0$, for $x=e_4$ we have $a_{14}=a_{24}=a_{34}=0$ and $e_{44}\neq 0$, for $x=e_2 +e_3$ we have $a_{12}=a_{23}$. Then $\phi$ is an automorphism of $M_k$. 
   
\end{proof}
\begin{proposition}
  Not every local automorphism on $S_k$ and $P_{2,1}$ is an automorphism.
\end{proposition}
\begin{proof}
\begin{itemize}
 \item For $S_k$, consider \[  \phi = 
\begin{pmatrix}
1 & 0 & 0 & 0 \\
0 & 1 & 0 & 0 \\
0 & 0 & 1 & 0 \\
0 & 0 & 1 & -1
\end{pmatrix}. \] It is clear that $\phi $ is not an automorphism of $S_k$. $\phi$ is a local automorphism, in fact, for $x=\alpha_1 x_1 +\alpha_2 x_2+ \alpha_3 y_1 +\alpha_ 4 y_2$, then $\phi(x) = \phi_x(x)$ such that, if $\alpha_3 \neq 0$ we have $a=1$ and $b=\frac{\alpha_3 -2\alpha_4}{\alpha_3}$, and if $\alpha_3 =0$ we take $a=-1$ et $b=1$.
\item For  $P_{2,1}$, take the following counterexample: \[  \phi = 
\begin{pmatrix}
1 & 0 & 0 & 0 \\
0 & 2 & 1 & 0 \\
0 & 0 & 1 & 0 \\
0 & 0 & 0 & 1
\end{pmatrix}. \] It is clear that $\phi $ is not an automorphism on $P_{2,1}$. $\phi$ is a local automorphism, in fact, for $x=\alpha_1 x_1 +\alpha_2 x_2+ \alpha_3 x_3 +\alpha_ 4 y$, $\phi(x) = \phi_x(x)$ such that, if $\alpha_3 \neq 0$ we have $a=f=h=1$, $e=0,$ $b=\frac{\alpha_2+\alpha_3}{\alpha_3}$, if $\alpha_3 =0$ we take $a=2,$ $e=0$, $f=\frac{1}{2}, ~h=1$ and $b \in \mathbb{C}$.
\end{itemize}
\end{proof}
Since $P_{2,1}$ is perfect $\omega$-Lie superalgebras we can deduce the following:
\begin{remark}
On perfect $\omega$-Lie superalgebras not all local automorphisms are automorphisms.
\end{remark}
\subsection{$2$-Local automorphisms }
\begin{definition}
Let $\mathfrak{g}$ be an $\omega$-Lie superalgebra. A $($not necessary linear$)$ map $\phi :\mathfrak{g} \rightarrow \mathfrak{g}$ is called $2$-local automorphism, if for any $x,y \in \mathfrak{g}$ there exists an automorphism $\phi_{x,y} \in Aut(\mathfrak{g})$ such that $\phi(x)=\phi_{x,y}(x)$ and $\phi(y)=\phi_{x,y}(y)$.
\end{definition}
Let $\phi$ be a $2$-local automorphism, one can see easly that if $\phi$ is linear then $\phi$ is a local automorphism. To prove the linearity of $\phi$, it is sufficient to prove that $\phi(x+y)=\phi(x)+\phi(y)$ because we have $\phi(\lambda x )=\phi _{\lambda x,x}(\lambda x)= \lambda \phi_{x, \lambda x}(x)= \lambda \phi(x)$.
\begin{proposition}
$\phi$ is a $2$-local automorphism of the $\omega$-Lie superalgebras $H$ if and only if $\phi$ is an automorphism.
\end{proposition}
\begin{proof}
We will prove that $\phi$ is linear. for $x\in H$ and $\lambda\in\mathbb{C}$, there exists an automorphism $\phi_{x,y}$ such that  $\phi(x)=\phi_{x,y}(x)$ and $\phi(\lambda x)=\phi_{x,y}(\lambda x)$. Since $\phi_{x,y}$ is linear, then $\phi(\lambda x)=\lambda\phi( x)$.\\

For $x,\,y\in H$ there exists $a_{x,\,e_{3}},\,a_{x,\,e_{3}}\in\mathbb{C}$ and $\phi_{x,\,e_{3}},\,\phi_{y,\,e_{3}}\in Aut(H)$ such that
\begin{equation}\label{eqaut2}
  \phi(e_{3})=\phi_{x,\,e_{3}}(e_{3})=a_{x,\,e_{3}}e_{3},
\end{equation}
\begin{equation}\label{eqaut3}
  \phi(x)=\phi_{x,\,e_{3}}(x)= x_{1}e_{1}+x_{2}e_{2}+a_{x,\,e_{3}}x_{3}e_{3},
\end{equation}
\begin{equation}\label{eqaut4}
  \phi(e_{3})=\phi_{y,\,e_{3}}(e_{3})=a_{y,\,e_{3}}e_{3},
\end{equation}
\begin{equation}\label{eqaut5}
  \phi(y)=\phi_{y,\,e_{3}}(y)= y_{1}e_{1}+y_{2}e_{2}+a_{y,\,e_{3}}y_{3}e_{3},
\end{equation}

 From Equation \ref{eqaut2} and Equation \ref{eqaut4}, we obtain
 \begin{equation}\label{eqaut6}
 a_{x,\,e_{3}}=a_{y,\,e_{3}}.
 \end{equation}
 By definition and Equation \ref{eqaut6}, there exists $a\in \mathbb{C}$ such that

  \begin{align*}
 \phi(x+y) & =\phi_{x+y,\,e_{3}}(x+y)\\
  & =x_{1}e_{1}+x_{2}e_{2}+ax_{3}e_{3}+y_{1}e_{1}+y_{2}e_{2}+ay_{3}e_{3}\\
   & =\phi_{x+y,\,e_{3}}(x)+\phi_{x+y,\,e_{3}}(y)\\
   & =\phi(x)+\phi(y).
\end{align*}

 Then, $\phi$ is linear.\\

Since $\phi$ is a $2$-local automorphism and linear, then $\phi$ is a local automorphism, using Proposition \ref{autl1} we obtain that $\phi$ is an automorphism.
\end{proof}
\begin{proposition}
Any $2$-local automorphism on $N_k,~~ M_k, ~~Q,~~ P_{2,k},~~ T_k,  ~~ R_{t,k}$ and $S_k $ is an automorphism.
\end{proposition}
\begin{proof}
We present the proof for $P_{2,1}$, we can prove the proposition for the other cases by using the same approch.\\
 Let $\phi$ be a $2$-local automorphism on $P_{2,1}$ and $u=\alpha_1x_1+\alpha_2x_2+\alpha_3x_3+\alpha_4y\in P_{2,1}$, since $\phi(x_2)=\phi_{u,x_2}(x_2)=\phi_{u',x_2}(x_2)$, then for all $u' \in P_{2,1}$ we get, $$a_{u,x_2}=a_{u',x_2}=a_{x_3,x_2}=a,~~e_{u,x_2}=e_{u',x_2}=e_{x_3,x_2}=e,$$ and since $\phi(x_3)=\phi_{u,x_3}(x_3)=\phi_{u',x_3}(x_3)$, then for all $u' \in P_{2,1}$ we get, $$b_{u,x_3}=b_{u',x_3}=b_{x_3,x_2}=b,~~f_{u,x_3}=f_{u',x_3}=f_{x_3,x_2}=f.$$ 
 If $\alpha_2=0$ or $\alpha_3=0$, then $\phi(u)=\phi_{x_2,x_3}(u)$.\\In another hand we have $\phi(u)=\phi_{u,x_2}(u)=\phi_{u,x_3}(u)$, if $\alpha_2, \alpha_3 \neq0$, then \begin{center}
 $ \alpha_2 a_{u,x_2}+\alpha_3 b_{u,x_2}=\alpha_2 a_{u,x_3}+\alpha_3 b_{u,x_3}$, and $ \alpha_2 e_{u,x_2}+\alpha_3 f_{u,x_2}=\alpha_2 e_{u,x_3}+\alpha_3 f_{u,x_3}.$\end{center} Then \[
\begin{cases}
\alpha_2(a-a_{u,x_3})=\alpha_3(b-b_{u,x_2}),\\
\alpha_2(e-e_{u,x_3})=\alpha_3(f-f_{u,x_2}).
\end{cases}
\] Then  \begin{center} $a_{u,x_3}=\dfrac{\alpha_3}{\alpha_2}b_{u,x_2}-\dfrac{\alpha_3}{\alpha_2}b+a$ and $e_{u,x_3}=\dfrac{\alpha_3}{\alpha_2}f_{u,x_2}-\dfrac{\alpha_3}{\alpha_2}f+e$\end{center}
Also we have \begin{center} $a_{u,x_2}f_{u,x_2}-e_{x,x_2}b_{u,x_2}=1=a_{u,x_3}f_{u,x_3}-e_{u,x_3}b_{u,x_3}$ \end{center} Then \[ 
\begin{cases}
af_{u,x_2}-eb_{u,x_2}=1,\\
a_{u,x_3}f-be_{u,x_3}=1.
\end{cases}
\]
By substituting $a_{u,x_3}$ and $e_{u,x_3}$ we obtain 
\[ S=
\begin{cases}
af_{u,x_2}-eb_{u,x_2}=1,\\
bf_{u,x_2}-fb_{u,x_2}=\dfrac{\alpha_2}{\alpha_3}(fb-eb-1).
\end{cases}
\] Moreover $det(S)=af-eb=1 \neq0 $ then $S$ has a solution.\\
Then if $\alpha _4 =0 $ then $\phi=\phi_{u,x_2}$. Otherwise, since $\phi(u)=\phi_{u,x_2}(u)=\phi_{u,y}(u)$ then $h_{u,x_2}=h_{u,y}$ then $\phi=\phi_{u,x_2}$. Finally $\phi$ is an automorphism of $P_{2,1}$. 
\end{proof}
\begin{proposition}
On $P_{1,k},~ k \in \mathbb{C}$ not every $2-$local automorphism is an automorphism.
\end{proposition}
\begin{proof}
Let $\phi$ be a non linear map on $P_{1,k}$ defined by: $$\phi(u)=\alpha_1x_1+ \alpha_2 x_2+f(\alpha_1-\alpha_2,\alpha_3)x_3+ \alpha_4 y,$$
for all $u=\alpha_1 x_1 + \alpha_2 x_2+\alpha_3x_3+\alpha_4 y\in P_{1,k}$, such that $$f(\lambda_1, \lambda_2 )= \begin{cases}
\dfrac{\lambda_1^2}{ \lambda_2}, & \text{si }  \lambda_2 \neq 0,\\[2mm]
0, & \text{si }  \lambda_2=0.
\end{cases}$$
It is clear that $\phi$ is not an automorphism because it is not linear. Let us prove that $\phi$ is a $2$-local automorphism. Define a linear operator $D$ on $P_{1,k}$ by: $$D(u)=\alpha_1 x_1+\alpha_2 x_2+(\alpha_1 a -\alpha_2 a+\alpha_3b)x_3 + \alpha_4 cy,$$
our goal is to prove that that $\phi(u)=D(u)$ and $\phi(v)=D(v)$, for all $v=\alpha_1' x_1 + \alpha_2' x_2+\alpha_3'x_3+\alpha_4' y\in P_{1,k}$, prove this equalities remains to find $a,b$ and $c$. Using two above equalities, we obtain these systems  \[
\begin{cases}
(\alpha_1  -\alpha_2 )a+\alpha_3b=f(\alpha_1  -\alpha_2, \alpha_3 ),\\
(\alpha_1'  -\alpha_2' )a+\alpha_3b=f(\alpha_1'  -\alpha_2', \alpha_3' ),
\end{cases}
\] then $c=1$ and since $f$ is a homogeneous function then the system has a solution. As a result $\phi$ is a $2-$ local automorphism on $P_{1,k}$ that is not an automorphism.
\end{proof}

\section{Super-biderivations}
In this section we give a complete description of super-biderivations of three and four dimensional non-Lie $\omega$-Lie superalgebras.
\begin{definition}
Let $\mathfrak{g}$ be an $\omega$-Lie superalgebra. A homogeneous bilinear map $\delta : \mathfrak{g} \times \mathfrak{g} \rightarrow \mathfrak{g}$ is called a super-biderivation of $\mathfrak{g}$ if $\delta$ satisfies the following conditions:
 $$\delta(x,\,y)=-(-1)^{|x||y|} \delta(y,\,x); \,\,\, skew-supersymmetry$$
 $$\delta([x,y],z)=(-1)^{|\delta||x|}[x,\delta(y,z)]+(-1)^{|y||z|}[\delta(x,z),y];$$
 for all homogeneous elements $x,y,z \in \mathfrak{g}$.
\end{definition}
 
 A super-biderivation $\delta$ of $\mathfrak{g}$ is of degree $\gamma\in \mathbb{Z}_{2}$ if $\delta$ is a super-biderivation such that $\delta(\mathfrak{g}_{\alpha},\,\mathfrak{g}_{\beta})\subseteq \mathfrak{g}_{\alpha+\beta+\gamma}$ for any $\alpha,\,\beta\in \mathbb{Z}_{2}$. Denote by $BDer_{\gamma}(\mathfrak{g})$ the set of all super-biderivations of degree $\gamma$ of $\mathfrak{g}$. We have $BDer(\mathfrak{g})=BDer_0(\mathfrak{g})\oplus BDer_1(\mathfrak{g})$, where $BDer(\mathfrak{g})$ represent the collection of all super-biderivations defined on $\mathfrak{g}$.\\

Now, let $\delta$ be a super-biderivation of a three dimensional $\omega$-Lie superalgebra $\mathfrak{g}$ and $x,y \in \mathfrak{g}$, such that $x=\sum_{i=1}^{3}x_{i}e_{i}$ and $y=\sum_{i=1}^{3} y_{i}e_{i}$. Then, by the bilinearity of $\delta$, we obtain,
\begin{equation}\label{bid}
\delta(x,y)=\sum_{i=1}^{3} \sum_{j=1}^{3} x_{i} y_{j} \delta(e_i,e_j)=\sum_{i=1}^{3} \sum_{j=1}^{3} x_{i} y_{j} \delta_{e_i}(e_j).
\end{equation}
\begin{proposition}
Let $(\mathfrak{g},\,[,])$ be a three dimensional $\omega$-Lie superalgebra over $\mathbb{C}$. Then, $\delta$ is a super-biderivation of $\mathfrak{g}$ if $\delta(x,y)=\lambda_{x,\,y}e_{3}$, for all $x,y \in \mathfrak{g}$.
\end{proposition}
\begin{proof}
First case: $|\delta|=0$.\\
We have
$$\delta(e_{i},[y,z])=[\delta(e_{i},\,y),z]+(-1)^{(|\delta|+|e_{i}|)|y|}[y,\delta(e_{i},z)] \text{ for } i=1,\,2,\,3.$$
Then, $\delta_{e_{1}},\,\delta_{e_{2}} \in Der_0(\mathfrak{g})$ and
$\delta_{e_{3}} \in Der_1(\mathfrak{g})$.\\
Therefore, the matrices of $\delta_{e_i},\,i=1,\,2,\,3$ are of the forme:\\
$Mat\delta_{e_1}=\begin{pmatrix}
0&0 &0\\
0& 0& 0 \\
0& 0& a_{1}
\end{pmatrix},$
$Mat\delta_{e_2}=\begin{pmatrix}
0&0 &0\\
0& 0& 0 \\
0& 0& a_{2}
\end{pmatrix},$
$Mat\delta_{e_3}=\begin{pmatrix}
0&0 &0\\
0& 0& 0 \\
b& b& 0
\end{pmatrix}.$
\\Since,  $$\delta(e_{i},\,e_{j})=-(-1)^{|e_{i}||e_{j}|} \delta(e_{j},\,e_{i}) \text{ for } i,\,j=1,\,2,\,3,$$
Then, $a_{1}=-b$ and $a_{2}=-b$. Then,
 $$\delta(x,y)=\sum_{i=1}^{3} \sum_{j=1}^{3} x_{i} y_{j} \delta(e_i,e_j)$$
 $$= b((x_{3} y_{1}-x_{1} y_{3})+(x_{3} y_{2}-x_{2} y_{3})) e_3.$$

 Second case: $|\delta|=1$.\\
We have
$$\delta(e_{i},[y,z])=[\delta(e_{i},\,y),z]+(-1)^{(|\delta|+|e_{i}|)|y|}[y,\delta(e_{i},z)] \text{ for } i=1,\,2,\,3.$$
Then, $\delta_{e_{1}},\,\delta_{e_{2}} \in Der_1(\mathfrak{g})$ and
$\delta_{e_{3}} \in Der_0(\mathfrak{g})$.\\
Therefore, the matrices of $\delta_{e_i},\,i=1,\,2,\,3$ are of the forme:\\
$Mat\delta_{e_1}=\begin{pmatrix}
0&0 &0\\
0& 0& 0 \\
b_{1}& b_{1}& 0
\end{pmatrix},$ $Mat\delta_{e_2}=\begin{pmatrix}
0&0 &0\\
0& 0& 0 \\
 b_{2}&  b_{2}& 0
\end{pmatrix},$
$Mat\delta_{e_3}=\begin{pmatrix}
0&0 &0\\
0& 0& 0 \\
0& 0 & a
\end{pmatrix}.$
Since,  $$\delta(e_{i},\,e_{j})=-(-1)^{|e_{i}||e_{j}|} \delta(e_{j},\,e_{i}) \text{ for } i,\,j=1,\,2,\,3,$$
Then, $b_{1}=0$ and $b_{2}=0$. Then,
 $$\delta(x,y)=\sum_{i=1}^{3} \sum_{j=1}^{3} x_{i} y_{j} \delta(e_i,e_j)$$
 $$= ax_{3} y_{3}e_3.$$
 \end{proof}
\begin{proposition}
Let $\mathfrak{g}$ be a four dimensional $\omega$-Lie superalgebra, and $\delta$ be a super-biderivation of $\mathfrak{g}$, then, \\ If $\mathfrak{g}=P_{1,k}$ then,
\[
\delta \in
\begin{cases}
\mathbb{C}x_3 \oplus \mathbb{C}y, & |\delta| = 0,\\
\mathbb{C}y, & |\delta| = 1.
\end{cases}
\]
If $\mathfrak{g}=N_k$ then,
\[
\delta \in \mathbb{C}y
\]
If $\mathfrak{g}=M_k$ or $\mathfrak{g}=Q$ or $\mathfrak{g}=P_{2,k}$ then,
\[
\delta \in
\begin{cases}
0, & |\delta| = 0,\\
\mathbb{C}y, & |\delta| = 1.
\end{cases}
\]
If $\mathfrak{g}=T_k$ then, $$\delta =0$$
If $\mathfrak{g}=R_{t,k}$ or $\mathfrak{g}=S_k$ then,
\[
\delta \in \mathbb{C}y_1 \oplus \mathbb{C}y_2.
\]
\end{proposition}
\begin{proof}
Let $\delta$ be super-biderivation on $P_{1,1}$.\\
 If $|\delta|=0$ then $\delta_{x_1},\delta_{x_2}\in Der_0(\mathfrak{g}) $ and $\delta_{y}\in Der_1(\mathfrak{g}) $. Therefore the matrices of $\delta_{x_1},\delta_{x_2}$ and $\delta_{y}$ are of the forme  \begin{center}$ Mat\delta_{x_1}=
\begin{pmatrix}
0 & 0 & 0 & 0\\
0 & 0 & 0 & 0\\
a_1 & -a_1 & b_1 & 0\\
0 & 0 & 0 & c_1
\end{pmatrix}$, $~~~~Mat\delta_{x_2}=
\begin{pmatrix}
0 & 0 & 0 & 0\\
0 & 0 & 0 & 0\\
a_2 & -a_2 & b_2 & 0\\
0 & 0 & 0 & c_2
\end{pmatrix}$, $~~~~ Mat \delta_{x_3}=
\begin{pmatrix}
0 & 0 & 0 & 0\\
0 & 0 & 0 & 0\\
a_3 & -a_3 & b_3 & 0\\
0 & 0 & 0 & c_3
\end{pmatrix}$, $~~~~Mat\delta_{y}=
\begin{pmatrix}
0 & 0 & 0 & 0\\
0 & 0 & 0 & 0\\
0 & 0 & 0 & 0\\
e_4 & f_4 & 0 & 0
\end{pmatrix}$
\end{center}
Since $\delta$ is super-symmetric then $a_1 =a_2=b_3=c_3=0$, $a_3=b_2 =-b_1$, $e_4=-c_1$ and $f_4=-c_2$. Then $\delta\in \mathbb{C}x_3\oplus \mathbb{C}y$ \\ 
If $|\delta|=1$ then $\delta_{x_1},\delta_{x_2}\in Der_1(\mathfrak{g}) $ and $\delta_{y}\in Der_0(\mathfrak{g}) $. Therefore the matrices of $\delta_{x_1},\delta_{x_2}$ and $\delta_{y}$ are of the forme:  \begin{center}$ Mat\delta_{x_1}=
\begin{pmatrix}
0 & 0 & 0 & 0\\
0 & 0 & 0 & 0\\
0 & 0 & 0 & 0\\
e_1 & f_1 & 0 & 0
\end{pmatrix}$, $~~~~Mat\delta_{x_2}=
\begin{pmatrix}
0 & 0 & 0 & 0\\
0 & 0 & 0 & 0\\
0 & 0 & 0 & 0\\
e_2 & f_2 & 0 & 0
\end{pmatrix}$, $~~~~ Mat \delta_{x_3}=
\begin{pmatrix}
0 & 0 & 0 & 0\\
0 & 0 & 0 & 0\\
0 & 0 & 0 & 0\\
e_3 & f_3 & 0 & 0
\end{pmatrix}$, $~~~~Mat\delta_{y}=
\begin{pmatrix}
0 & 0 & 0 & 0\\
0 & 0 & 0 & 0\\
a_4 & -a_4 & 0 & 0\\
0 & 0 & 0 & c_4
\end{pmatrix}$
\end{center} 
Since $\delta$ is super-symmetric then $e_1=f_2=e_3=f_3=a_4=0$ and $e_2=-f_1$. Then $\delta \in \mathbb{C}y.$ \\
The description of super-biderivation of the other cases are obtained similarly.
\end{proof}
 \section{Super-commuting maps}
 In this section we prove that any super-commuting map on three dimensional non-Lie $\omega$-Lie superalgebra is a scalar multiple of the identity map. The same result is true for dimension four except $P_{1,0}$.
 \begin{definition}[see, \cite{XWH16}]
A linear map $f$ is called a linear super-commuting map of $\mathfrak{g}$, if $[f(x),x]=0$ for all $x \in \mathfrak{g}$ .
\end{definition}
\begin{proposition}\label{commsuper}
  Let $\mathfrak{g}$ be one of the $3$-dimensional $\omega$-Lie superalgebras, then every super-commuting of $\mathfrak{g}$ is a scaler multiple of the identity map.
\end{proposition}
\begin{proof}
First case $\mathfrak{g}= H$.\\
  Let $f:\mathfrak{g}\rightarrow \mathfrak{g}$ be a super-commuting map on $\mathfrak{g}$ and

   $Mat_{f}=\begin{pmatrix}
a_{11}&a_{12} &a_{13}\\
a_{21}& a_{22}& a_{23} \\
a_{31}& a_{32}& a_{33}
\end{pmatrix}$
its matrix.\\

Since $[f(e_{i}),\,e_{i}]=0$ for $i=1,\,2,\,3$, we have
 $$Mat_{f}=\begin{pmatrix}
a_{11}& 0 & 0\\
0& a_{22}&  a_{23}  \\
0& a_{32}& a_{33}
\end{pmatrix}$$

Since $[f(e_{1}+e_{2}),\,e_{1}+e_{2}]=0$, then,

$$x_{11}=x_{22},\,x_{32}=0.$$

Since $[f(e_{1}+e_{3}),\,e_{1}+e_{3}]=0$, then,

  $$x_{11}=x_{33}=0,\,x_{23}=0.$$

Then, $f$ is scaler multiple of the identity map of $H$.\\

Second case $\mathfrak{g}= A_{\alpha}$.\\
  Let $f:\mathfrak{g}\rightarrow \mathfrak{g}$ be a super-commuting map on $\mathfrak{g}$ and

   $Mat_{f}=\begin{pmatrix}
a_{11}&a_{12} &a_{13}\\
a_{21}& a_{22}& a_{23} \\
a_{31}& a_{32}& a_{33}
\end{pmatrix}$
its matrix.\\

Since $[f(e_{i}),\,e_{i}]=0$ for $i=1,\,2,\,3$, we have
 $$Mat_{f}=\begin{pmatrix}
a_{11}& 0 & 0\\
0& a_{22}& 0 \\
0& 0& a_{33}
\end{pmatrix}$$

Since $[f(e_{1}+e_{2}),\,e_{1}+e_{2}]=0$, then,

$$x_{11}=x_{22},\,x_{33}=0.$$

Since $[f(e_{1}+e_{3}),\,e_{1}+e_{3}]=0$, then,

  $$x_{11}=x_{22}=0.$$

Then, $f=0$.\\
In the same way we show the other cases.
\end{proof}
 \begin{proposition}
   Every super-commuting map on $P_{1,k}, k\neq 0$, $Q$, $M_k$, $N_k $ , $P_{2,k}$, $S_k$, $T_k$ , $R_{t,k}$, where $k,t \in \mathbb{C}$, is a scalar multiple of the identity map.
\end{proposition}
 \begin{proof}

Let $f$ be a super-commuting map on $S_{k}$, and let $A=(a_{ij})_{1 \leq i,j \leq 4}$, the matrix of $f$, since $[f(x_i),x_i]=0,~ [f(y),y]=0$, for $i=1,2,3$ then 
$$a_{21}=ka_{31}=a_{12}=a_{32}=a_{42}=a_{13}=a_{23}=0,~~ a_{31}=-ka_{41},~~ka_{14}=-a_{24},$$
 as $[f(y_1 +y_2),y_1 +y_2]=0$, then we have \begin{center} $a_{14}=a_{24}=0$, \end{center} as $[f(x_2 +y_1),x_2 +y_1]=0$, then we have \begin{center}
$a_{43}=0$, and $a_{33}=a_{22}$,\end{center} as $[f(x_2 +y_2),x_2 +y_2]=0$, then we have \begin{center}$a_{34}=0$, and $a_{22}=a_{44}$,\end{center} as $[f(x_1 +x_2),x_1 +x_2]=0$, then we have \begin{center} $a_{22}=a_{11},~~a_{31}=a_{41}=0$.\end{center} Then $$f= \lambda Id.$$ \\ We follow the same line of reasoning for the other cases.
\end{proof}
\begin{remark}
    On $P_{1,0}$ not any super-commuting map is a scalar multiple of the identity map. Let us take for example the linear map $f$ defined by: \begin{center}
    $f(x_1)=x_1 , f(x_2)=x_2, f(x_3)=x_3$ 	and $ f(y)= ay$ where $a \in \mathbb{C} \diagdown \{1 \}$,
    \end{center}  we can prove easly that $f$ is a super-commuting map.
\end{remark}
  
  \begin{proposition}
      Let $\mathfrak{g} $ be a three or four dimentional non-Lie $\omega$-Lie superalgebra, then $Cent(\mathfrak{g}) =\{ \lambda Id /~~ \lambda \in \mathbb{C} \}.$
  \end{proposition}
   \begin{proof}
       Since for all $x \in \mathfrak{g }$, $[x,x]=0$ then for all $f \in Cent(\mathfrak{g}) $,  $f$ is a super-commuting map, then by the above proposition we have $Cent(\mathfrak{g}) =\{ \lambda Id / \lambda \in \mathbb{C} \}$.
   \end{proof}


\begin{thebibliography}{99}
\bibitem{AyupovArzikulov14}
Ayupov Sh. A., Arzikulov F. N.,
2-Local derivations on semi-simple Lie algebras,
Linear Algebra and its Applications, 474 (2015), 1--11.

\bibitem{AyupovKud16a}
Ayupov Sh. A., Kudaybergenov K. K.,
2-Local automorphisms on finite-dimensional Lie algebras,
Linear Algebra and its Applications, 507 (2016), 121--131.

\bibitem{AyupovKud16b}
Ayupov Sh. A., Kudaybergenov K. K.,
Local derivations on finite-dimensional Lie algebras,
Linear Algebra and its Applications, 493 (2016), 381--398.

\bibitem{BL23}
Bai W., Liu W.,
Superbiderivations of simple modular Lie superalgebras of Witt type and special type,
Algebra Colloquium, 30 (2023), no. 2, 181--192.

\bibitem{BN05}
Bobieński M., Nurowski P.,
Irreducible SO(3) geometry in dimension five,
Journal für die reine und angewandte Mathematik, 605 (2005), 51--93.

\bibitem{BZ18}
Bre\v{s}ar M., Zhao K.-M.,
Biderivations and commuting linear maps on Lie algebras,
Journal of Lie Theory, 28 (2018), 885--900.

\bibitem{D18}
Dobrev V. K.,
Invariant Differential Operators. Volume 3: Supersymmetry,
De Gruyter Studies in Mathematical Physics, 49 (2018).

\bibitem{FD17}
Fan G., Dai X.,
Super-biderivations of Lie superalgebras,
Linear and Multilinear Algebra, 65 (2017), 58--66.

\bibitem{HWX16}
Han X., Wang D., Xia C.,
Linear commuting maps and biderivations on the Lie algebras $W(a,b)$,
Journal of Lie Theory, 26 (2016), 777--786.

\bibitem{Kad90}
Kadison R. V.,
Local derivations,
Journal of Algebra, 130 (1990), 494--509.

\bibitem{KhudoyberdiyevMuratova24}
Khudoyberdiyev A., Muratova K.,
Solvable Leibniz superalgebras whose nilradical has the characteristic sequence $(n-1,1\mid m)$ and nilindex $n+m$,
Communications in Mathematics, 32 (2024), no. 2, 27--54.

\bibitem{LS90}
Larson D. R., Sourour A. R.,
Local derivations and local automorphisms of $B(X)$,
Proceedings of Symposia in Pure Mathematics, 51 (Part 2) (1990), 187--194.

\bibitem{N07}
Nurowski P.,
Deforming a Lie algebra by means of a 2-form,
Journal of Geometry and Physics, 57 (2007), no. 5, 1325--1329.

\bibitem{N08}
Nurowski P.,
Distinguished dimensions for special Riemannian geometries,
Journal of Geometry and Physics, 58 (2008), no. 9, 1148--1170.

\bibitem{O24}
Oubba H.,
2-Local Derivations and Automorphisms and Biderivations of Complex $\omega$-Lie Algebras,
Le Matematiche, 79 (2024), 135--150.

\bibitem{Varadarajan04}
Varadarajan V. S.,
Supersymmetry for Mathematicians: An Introduction,
Courant Lecture Notes, 11,
American Mathematical Society, 2004.

\bibitem{WYC11}
Wang D., Yu X., Chen Z.,\
Biderivations of parabolic subalgebras of simple Lie algebras,\
Communications in Algebra, 39 (2011), 4097--4104.
\bibitem{WY13}
Wang D., Yu X.,
Biderivations and linear commuting maps on the Schr\"odinger--Virasoro Lie algebra,
Communications in Algebra, 41 (2013), 2166--2173.
\bibitem{Wu2024}
Wu Q., Gao S., Liu D., Ye C.,
Local derivations and local automorphisms on the super Virasoro algebras,
Communications in Algebra, 52 (2024), 2616--2625.
\bibitem{XWH16}
Xia C., Wang D., Han X.,
Linear super-commuting maps and super-biderivations on the super-Virasoro algebras,
Communications in Algebra, 44 (2016), no. 12, 5342--5350.
\bibitem{XW15}
Xu H., Wang L.,
The properties of biderivations on Heisenberg superalgebras,
Mathematica Aeterna, 5 (2015), no. 2, 285--291.

\bibitem{YT18}
Yuan J., Tang X.,
Super-biderivations of classical simple Lie superalgebras,
Aequationes Mathematicae, 92 (2018), no. 1, 91--109.

\bibitem{ZC21}
Zhou J., Chen L.,
On low-dimensional complex $\omega$-Lie superalgebras,
Advances in Applied Clifford Algebras, 31 (2021), 54.

\bibitem{ZCM18}
Zhou J., Chen L., Ma Y., Sun B.,
On $\omega$-Lie superalgebras,
Journal of Algebra and Its Applications, 17 (2018), 1850212.

\end{thebibliography}
\end{document}